\documentclass[11pt]{amsart}

\usepackage[T1]{fontenc}
\usepackage{amsmath,amssymb,amsthm}
\usepackage[margin=1.15in]{geometry}
\usepackage[hidelinks]{hyperref}
\usepackage{enumerate}

\subjclass[2020]{35J92, 35B65, 49N60}

\newtheorem{theorem}{Theorem}[section]
\newtheorem{proposition}[theorem]{Proposition}
\newtheorem{lemma}[theorem]{Lemma}

\newtheorem*{maintheorem}{Main Theorem}

\theoremstyle{remark}
\newtheorem{remark}[theorem]{Remark}

\newcommand{\R}{\mathbb R}
\newcommand{\dd}{\,\mathrm{d}}
\newcommand{\diver}{\operatorname{div}}
\newcommand{\osc}{\operatorname{osc}}
\newcommand{\op}{\mathrm{op}}
\newcommand{\norm}[1]{\left\lVert #1\right\rVert}

\newcommand{\loc}{\mathrm{loc}}
\newcommand{\ii}{\mathrm{i}}

\title{Sharp gradient regularity for planar
orthotropic $p$-harmonic functions}

\author{Yigit Katgi}
\email{yigit.katgi@gmail.com}

\makeatletter
\let\originalsetauthors\@setauthors
\renewcommand{\@setauthors}{%
    \originalsetauthors
    \par\nobreak
    \vspace{0.5em}
    \begingroup
    \centering
    \normalfont\small
    Mathematical Institute, University of Oxford\\
    Oxford, United Kingdom\par
    \endgroup
}
\makeatother

\keywords{Orthotropic $p$-Laplace equation,
sharp gradient regularity, degenerate and singular elliptic equations,
maximum principle}

\begin{document}

\begin{abstract}
We determine the sharp gradient H\"older regularity of local
weak solutions of the planar orthotropic $p$-Laplace equation
for the full range $1<p<\infty$.
The sharp exponent is $1/(p-1)$ for $p>2$, thereby resolving
a conjecture of Bousquet and Brasco from 2016, and $p/2$
for $1<p<2$.
The principal ingredient is a maximum principle for a
nonlinear analogue of the holomorphic divided difference.
The regularity in the singular regime follows from the
resulting two-point estimate by means of a stream function,
and its sharpness is established by an explicit construction.
As a further consequence, in the degenerate regime we obtain
local boundedness of the distributional derivatives
$\partial_i(|u_i|^{p-2}u_i)$, $i=1,2$.
\end{abstract}

\maketitle

\section{Introduction}

Let $\Omega\subset\R^2$ be open and let $1<p<\infty$.
We consider the orthotropic $p$-Laplace equation
\begin{equation}\label{eq:main}
    \sum_{i=1}^2
    \partial_i\bigl(|u_i|^{p-2}u_i\bigr)=0
    \qquad\text{in }\Omega,
\end{equation}
where $u_i=\partial_i u$. Throughout, we write
\[
    a_p(t)=|t|^{p-2}t,
    \qquad t\in\R.
\]
By a local weak solution of \eqref{eq:main}
we mean a function $u\in W^{1,p}_{\loc}(\Omega)$
satisfying
\[
    \sum_{i=1}^2
    \int_\Omega
    a_p(u_i)\partial_i\varphi\dd x=0
    \qquad
    (\varphi\in C_c^\infty(\Omega)).
\]
By convexity, this is equivalent to local
minimality of the functional
\[
    \mathcal F(v;B)
    =
    \frac1p\int_B\sum_{i=1}^2|v_i|^p\dd x
\]
with respect to variations in $W^{1,p}_0(B)$
on every disk $B\Subset\Omega$.

Unlike the classical $p$-Laplace equation
\[
    \diver\bigl(|\nabla u|^{p-2}\nabla u\bigr)=0,
\]
equation \eqref{eq:main} is not invariant under
arbitrary rotations of the spatial coordinates.
More importantly, the Hessian of the integrand
of $\mathcal F$ away from the coordinate axes is
\[
    (p-1)
    \begin{pmatrix}
        |\xi_1|^{p-2}&0\\
        0&|\xi_2|^{p-2}
    \end{pmatrix}.
\]
Thus, whereas the classical $p$-Laplacian
degenerates or becomes singular only at critical
points of the solution, the orthotropic equation
may degenerate or become singular at nonzero gradients
whenever one of their components vanishes.

For the classical $p$-Laplace equation,
interior $C^{1,\alpha}$ regularity has long
been established \cite{Lewis,Tolksdorf}.
In the plane, the sharp qualitative regularity
was determined by Iwaniec and Manfredi \cite{IM}
using quasiregular methods. For the inhomogeneous
equation with bounded right-hand side and $p>2$, the sharp
gradient H\"older exponent $1/(p-1)$ was obtained
by Ara\'ujo, Teixeira and Urbano \cite{ATU}.
For quantitative higher-order regularity and
estimates for the nonlinear flux, we refer to
\cite{BDW,MSTU}.

The regularity theory for the orthotropic
equation is considerably less developed.
Local Lipschitz regularity was established in
the plane by Bousquet, Brasco and Julin \cite{BBJ}
and subsequently in arbitrary dimensions by
Bousquet, Brasco, Leone and Verde \cite{BBLV}
in the degenerate regime.
In the plane, Bousquet and Brasco \cite{BB}
proved interior $C^1$ regularity for the full
range $1<p<\infty$.
Lindqvist and Ricciotti \cite{LR} subsequently
obtained a logarithmic modulus of continuity
for the gradient when $p\ge2$, while Ricciotti
\cite{Ricciotti} treated the singular regime
$1<p<2$. We also refer to Lacombe and Lamy
\cite{LL} for gradient continuity results for
more general planar degenerate elliptic equations.

In Remark~1.1 of \cite{BB}, Bousquet and Brasco
observed that the function
\[
    u_*(x_1,x_2)
    =
    |x_1|^{p/(p-1)}-|x_2|^{p/(p-1)}
\]
is a local weak solution of \eqref{eq:main}.
For $p>2$, its gradient is locally H\"older
continuous with exponent $1/(p-1)$, but with
no larger exponent. They conjectured that
this is the sharp regularity of local
weak solutions.

The purpose of this paper is to prove this conjecture
and, moreover, to determine the sharp gradient
H\"older regularity in the singular regime $1<p<2$.

Shortly after the first version of the present paper
appeared, Miao and Xiao \cite{MX} obtained interior
$C^{1,\alpha}$ regularity for the full range
$1<p<\infty$, with a non-explicit H\"older exponent, by a different approach based on intrinsic
rescaling and an improvement of flatness, treating
the singular regime by planar duality.
Their work prompted us to make explicit the regularity
consequences of our argument in the singular regime.
Upon revisiting the two-point estimate underlying
our proof, we found that planar duality yields a
stronger exponent than that obtained by applying
duality directly to the gradient H\"older estimate.
We establish the sharpness of this exponent by
an explicit construction.

\begin{maintheorem}
Let $1<p<\infty$. Every local weak solution
$u\in W^{1,p}_{\loc}(\Omega)$ of \eqref{eq:main}
is a $C^{1,\alpha}_{\loc}(\Omega)$ function, where
\[
    \alpha=
    \begin{cases}
        p/2, & 1<p<2,\\[2pt]
        1/(p-1), & 2\le p<\infty.
    \end{cases}
\]
The exponent is sharp for $p\ne2$,
while for $p=2$ the solution is real analytic.
\end{maintheorem}

In fact, our method yields the following
quantitative interior estimates.

\begin{theorem}\label{thm:quantitative}
Let $1<p<\infty$ and let $u\in W^{1,p}_{\loc}(\Omega)$
be a local weak solution of \eqref{eq:main}.
Let $\alpha$ be as in the Main Theorem.
There exists $C_p>0$ such that for every
disk $B_R\Subset\Omega$,
\begin{equation}\label{eq:holder}
    [\nabla u]_{C^{0,\alpha}(B_{R/2})}
    \le
    C_p R^{-\alpha}
    \norm{\nabla u}_{L^\infty(B_R)}.
\end{equation}
Moreover, if $p>2$, then
\begin{equation}\label{eq:flux}
    \max_{i=1,2}
    \norm{\partial_i a_p(u_i)}_{L^\infty(B_{R/2})}
    \le
    C_p R^{-1}
    \norm{\nabla u}_{L^\infty(B_R)}^{p-1}.
\end{equation}
The derivatives in \eqref{eq:flux} are understood
in the distributional sense.
\end{theorem}
The principal ingredient of the proof is a
maximum principle for a nonlinear analogue of
the holomorphic divided difference.

Recall that if $v$ is harmonic in the plane,
then its complex gradient
\[
    F(z)=v_1-\ii v_2
\]
is holomorphic. For any fixed interior point
$z_0$, the divided difference
\[
    \frac{F(z)-F(z_0)}{z-z_0}
\]
extends holomorphically across $z_0$.
The maximum modulus principle therefore
provides an interior estimate for increments
of the gradient in terms of its boundary
oscillation.

Our approach is to recover an analogue of
this argument for classical solutions of the
more general equation
\[
    \partial_1 f(v_1)+\partial_2 f(v_2)=0,
    \qquad f\in C^1(\R),\quad f'>0.
\]
Combining increments of the gradient with
increments of the rotated nonlinear flux,
we construct a scalar quantity which reduces
to the modulus of the holomorphic divided
difference in the harmonic case. We show
that this quantity satisfies a maximum
principle whose resulting bound is independent
of the lower ellipticity bound
(Proposition~\ref{prop:max}).

In particular, for solutions on a disk
$B=B_s(y)$, we obtain the two-point estimate
\begin{align*}
    &\bigl(f(\nabla v(x))-f(\nabla v(y))\bigr)
    \cdot
    \bigl(\nabla v(x)-\nabla v(y)\bigr)\\
    &\qquad\le
    \frac{2\Lambda}{s}\osc_B\nabla v\,
    |\nabla v(x)-\nabla v(y)|\,|x-y|,
\end{align*}
where $f$ acts componentwise and $\Lambda$
is an upper bound for $f'$ on the range of
the gradient components
(Proposition~\ref{prop:increment}).

In the degenerate regime, the sharp H\"older exponent
follows from the scalar monotonicity inequality
for $a_p$, by applying the preceding estimate to
the regularised orthotropic $p$-Laplace equation
and passing to the limit.
In the singular regime, we apply the same two-point
estimate to the stream function, which satisfies
the orthotropic equation with conjugate exponent
$p/(p-1)>2$.
The sharpness of the resulting exponent $p/2$
is established by an explicit example.
The same maximum principle also yields the flux
estimate in \eqref{eq:flux}.

The paper is organised as follows.
In Section~2 we introduce the regularisation
scheme and establish the necessary preliminary
estimates. Section~3 is devoted to the
construction of the nonlinear divided
difference and the proof of its maximum
principle. In Section~4 we derive the
two-point and flux estimates, and in
Section~5 we prove the Main Theorem and
Theorem~\ref{thm:quantitative}, including
the sharpness of the gradient H\"older
exponents in both regimes.

\subsection{Notation}

For a vector-valued function $w$ on a set
$E\subset\R^2$, we write
\[
    [w]_{C^{0,\alpha}(E)}
    =
    \sup_{\substack{x,y\in E\\x\ne y}}
    \frac{|w(x)-w(y)|}{|x-y|^\alpha},
    \qquad
    \osc_E w=\sup_{x,y\in E}|w(x)-w(y)|.
\]
All vector norms are Euclidean, and
$\norm{P}_{\op}$ denotes the corresponding
matrix operator norm.
We write $B_R(y)$ for the open disk of radius $R$
centred at $y$.
Disks denoted by $B_R$ and $B_{R/2}$ in the same
estimate are concentric.
The symbols $c_p,C_p$ denote positive constants
depending only on $p$, whose values may change
from line to line.

\subsection*{Acknowledgements}

The author is deeply grateful to Jan Kristensen, whose
guidance and suggestions led him to the problem considered
in this paper. His encouragement, generosity with his time,
and many stimulating mathematical discussions have been
invaluable throughout the development of this work.
The author is particularly grateful for his careful
reading of the original proof and for his insightful
suggestions, which led to a substantial simplification
of the argument presented here.
This work was carried out under his supervision at the
Mathematical Institute of the University of Oxford.

\section{Regularisation and preliminary estimates}

Throughout this section, we assume $p>2$.
Fix a disk $D\Subset\Omega$.
We adopt the regularisation scheme of Lindqvist
and Ricciotti \cite[(2.1)]{LR}, up to a normalisation
by $p-1$. For $0<\varepsilon\le1$, consider
\begin{equation}\label{eq:energy}
    \mathcal F_\varepsilon(v;D)
    =
    \int_D
    \left(
        \sum_{i=1}^2\frac{|v_i|^p}{p(p-1)}
        +\frac{\varepsilon}{2}|\nabla v|^2
    \right)\dd x.
\end{equation}
By the direct method and strict convexity,
there exists a unique minimiser $u_\varepsilon$
in $u+W^{1,p}_0(D)$.
Set
\begin{equation}\label{eq:f-eps}
    f_\varepsilon(t)
    =
    \frac{a_p(t)}{p-1}+\varepsilon t,
    \qquad
    f_\varepsilon'(t)
    =
    |t|^{p-2}+\varepsilon.
\end{equation}
The Euler--Lagrange equation of \eqref{eq:energy} is
\begin{equation}\label{eq:reg}
    \sum_{i=1}^2
    \partial_i f_\varepsilon(u_{\varepsilon,i})=0
    \qquad\text{in }D.
\end{equation}

We recall the scalar inequality
\begin{equation}\label{eq:mono}
    (a_p(t)-a_p(s))(t-s)
    \ge 2^{2-p}|t-s|^p,
    \qquad t,s\in\R.
\end{equation}
Indeed, for $t>s$,
\[
    a_p(t)-a_p(s)
    =
    (p-1)\int_s^t |r|^{p-2}\dd r
    \ge
    2^{2-p}(t-s)^{p-1},
\]
since the integral of $|r|^{p-2}$ over an interval
of fixed length is smallest when the interval
is centred at zero.
Interchanging $t$ and $s$ gives \eqref{eq:mono}
for $s>t$.

\begin{lemma}\label{lem:reg}
The minimisers $u_\varepsilon$ satisfy:
\begin{enumerate}[(i)]
    \item $u_\varepsilon\in C^2_{\loc}(D)$
    for each $0<\varepsilon\le1$;
    \item for every disk $B\Subset D$,
    \[
        \sup_{0<\varepsilon\le1}
        \norm{\nabla u_\varepsilon}_{L^\infty(B)}
        <\infty;
    \]
    \item $u_\varepsilon\to u$ strongly in
    $W^{1,p}(D)$ as $\varepsilon\downarrow0$.
\end{enumerate}
\end{lemma}

\begin{proof}
Using $u$ as a competitor in \eqref{eq:energy} gives
\begin{equation}\label{eq:energy-bound}
    \int_D
    \bigl(
        |\nabla u_\varepsilon|^p
        +\varepsilon|\nabla u_\varepsilon|^2
    \bigr)\dd x
    \le C(p,u,D).
\end{equation}

We first prove (ii).
Take $u^{(k)}\in C^\infty(\overline D)$ converging
to $u$ in $W^{1,p}(D)$, and let $v^{(k)}_\varepsilon$
minimise \eqref{eq:energy} in
$u^{(k)}+W^{1,p}_0(D)$.
Minimality gives a uniform bound for
$\norm{\nabla v^{(k)}_\varepsilon}_{L^p(D)}$.
The interior Lipschitz estimate of Bousquet and
Brasco \cite[Lemma 2.2, estimate (2-9)]{BB},
together with the uniform energy bound, yields
\begin{equation}\label{eq:lip-approx}
    \norm{\nabla v^{(k)}_\varepsilon}_{L^\infty(B)}
    \le C(p,u,D,B),
    \qquad B\Subset D,
\end{equation}
with a constant independent of $k$ and $\varepsilon$.

For fixed $\varepsilon$, subtract the weak equations
for $v^{(k)}_\varepsilon$ and $u_\varepsilon$
and test with
\[
    (v^{(k)}_\varepsilon-u_\varepsilon)
    -(u^{(k)}-u)
    \in W^{1,p}_0(D).
\]
Here and below, $f_\varepsilon(\nabla v)$ denotes
the componentwise application of $f_\varepsilon$.
We obtain
\begin{align*}
 &\int_D
 \bigl(
     f_\varepsilon(\nabla v^{(k)}_\varepsilon)
     -f_\varepsilon(\nabla u_\varepsilon)
 \bigr)
 \cdot
 (\nabla v^{(k)}_\varepsilon-\nabla u_\varepsilon)
 \dd x\\
 &\qquad=
 \int_D
 \bigl(
     f_\varepsilon(\nabla v^{(k)}_\varepsilon)
     -f_\varepsilon(\nabla u_\varepsilon)
 \bigr)
 \cdot\nabla(u^{(k)}-u)\dd x.
\end{align*}
By \eqref{eq:mono}, the growth of $f_\varepsilon$,
H\"older's inequality and the energy bounds,
\[
    c_p
    \norm{
        \nabla v^{(k)}_\varepsilon
        -\nabla u_\varepsilon
    }_{L^p(D)}^p
    \le
    C(p,u,D)
    \norm{\nabla(u^{(k)}-u)}_{L^p(D)}
    \longrightarrow0.
\]
Consequently, \eqref{eq:lip-approx} passes to
$u_\varepsilon$, proving (ii).

For fixed $\varepsilon>0$, the function
$f_\varepsilon'$ is bounded above on the local
ranges of $u_{\varepsilon,i}$ and bounded below
by $\varepsilon$.
The standard difference quotient argument for
\eqref{eq:reg} gives
$u_{\varepsilon,i}\in W^{1,2}_{\loc}(D)$
and
\begin{equation}\label{eq:linearised}
    \sum_{j=1}^2
    \partial_j
    \bigl(
        f_\varepsilon'(u_{\varepsilon,j})
        \partial_j u_{\varepsilon,i}
    \bigr)=0,
    \qquad i=1,2.
\end{equation}
By the De Giorgi--Nash theorem, each
$u_{\varepsilon,i}$ is locally H\"older continuous.
Since $t\mapsto |t|^{p-2}$ is locally H\"older
continuous, the coefficients of \eqref{eq:linearised}
are locally H\"older continuous.
The interior divergence-form Schauder estimates
\cite[Section 8.11]{GT} therefore give
$u_{\varepsilon,i}\in C^{1,\gamma}_{\loc}(D)$
for some $\gamma>0$, proving (i).

Finally, writing
$\mathcal F_0=\mathcal F/(p-1)$, minimality gives
\[
    \mathcal F_0(u;D)
    \le\mathcal F_0(u_\varepsilon;D)
    \le\mathcal F_\varepsilon(u_\varepsilon;D)
    \le\mathcal F_\varepsilon(u;D)
    \longrightarrow\mathcal F_0(u;D).
\]
By \eqref{eq:energy-bound}, Poincar\'e's inequality
and weak lower semicontinuity, every weakly
convergent subsequence of $u_\varepsilon$ has a
limit minimising $\mathcal F_0$ in
$u+W^{1,p}_0(D)$.
Strict convexity identifies this limit with $u$.
Convergence of the energies and uniform convexity
of $L^p(D;\ell^p_2)$ give strong convergence of
the gradients in $L^p(D)$.
Poincar\'e's inequality then gives strong convergence
in $W^{1,p}(D)$, proving (iii).
See also \cite[Lemma 2.5]{LR}.
\end{proof}

\section{A maximum principle for nonlinear divided differences}

Throughout Sections 3 and 4, let $B=B_s(y)$ be a disk
and let $v\in C^2$ in a neighbourhood of $\overline B$
satisfy
\begin{equation}\label{eq:general}
    \partial_1 f(v_1)+\partial_2 f(v_2)=0,
    \qquad
    f\in C^1(\R),\quad f'>0.
\end{equation}
Let $I$ be the smallest closed interval containing
the ranges of $v_1$ and $v_2$ on $\overline B$, and set
\[
    \Lambda=\max_I f',
    \qquad
    \delta=\frac{\min_I f'}{\Lambda}>0.
\]
We seek estimates independent of $\delta$.

\subsection{Construction of the divided difference}

Suppose first that $v$ is harmonic.
Then
\[
    F(z)=v_1(x)-\ii v_2(x),
    \qquad z=x_1+\ii x_2,
\]
is holomorphic.
Writing $z_0=y_1+\ii y_2$, the divided difference
\[
    \frac{F(z)-F(z_0)}{z-z_0}
\]
extends holomorphically across $z_0$.
The maximum modulus principle gives
\[
    \frac{|F(z)-F(z_0)|}{|z-z_0|}
    \le
    \sup_{|\zeta-z_0|=s}
    \frac{|F(\zeta)-F(z_0)|}{s}
    \le
    \frac{\osc_B\nabla v}{s}.
\]
We seek an analogue of this estimate
for \eqref{eq:general}.

For $x\in\overline B$, define
\begin{equation}\label{eq:gq}
    g_i=v_i(x)-v_i(y),
    \qquad
    q_i=\frac{f(v_i(x))-f(v_i(y))}{\Lambda},
    \qquad i=1,2.
\end{equation}
By monotonicity and the choice of $\Lambda$,
\begin{equation}\label{eq:gq-bounds}
    q_i^2\le g_iq_i,
    \qquad
    g_iq_i\ge\delta g_i^2,
    \qquad
    |q|\le|g|,
    \qquad
    g\cdot q\ge\delta|g|^2.
\end{equation}
Let $J(z_1,z_2)=(-z_2,z_1)$ and set
\[
    d=(x_2-y_2,x_1-y_1),
    \qquad
    G(x,\vartheta)
    =
    g(x)\cos\vartheta+Jq(x)\sin\vartheta.
\]
The rotated flux is natural in view of
\eqref{eq:general}; compare \cite{LL}.
As we shall see, $g$, $Jq$ and $d$ satisfy
the same first-order system.

If $f(t)=t$, then $q=g$, and $G(x,\vartheta)$
parametrises the circle of radius $|g|$.
For general $f$, this circle is replaced by
an ellipse.
Indeed, whenever $g\ne0$, the matrix
\[
    P=(g\ \ Jq)
\]
is invertible, since
\begin{equation}\label{eq:detP}
    \det P=g\cdot q>0.
\end{equation}
Consequently, there exists a unique positive
number $m(x)$ and an angle $\theta(x)$,
unique modulo $2\pi$, such that
\begin{equation}\label{eq:identity}
    G(x,\theta(x))=m(x)d(x).
\end{equation}
Equivalently, we define
\begin{equation}\label{eq:m-formula}
    m(x)=
    \begin{cases}
        \displaystyle\frac1{|P(x)^{-1}d(x)|},
        &g(x)\ne0,\\[8pt]
        0,&g(x)=0,\quad x\ne y.
    \end{cases}
\end{equation}
For $f(t)=t$, this reduces to
\[
    m(x)
    =
    \frac{|\nabla v(x)-\nabla v(y)|}{|x-y|}.
\]
Thus $m$ plays the role of the modulus of
a nonlinear divided difference.

\begin{proposition}\label{prop:max}
The function $m$ defined by \eqref{eq:m-formula}
is continuous on $\overline B\setminus\{y\}$
and satisfies
\begin{equation}\label{eq:max}
    \sup_{B\setminus\{y\}}m
    \le
    \sup_{\partial B}m
    \le
    \frac{\sqrt2}{s}\osc_B\nabla v.
\end{equation}
In particular, the estimate is independent
of $\delta$.
\end{proposition}

\begin{proof}
We divide the proof into three steps.

\smallskip
\noindent
\emph{Step 1. Continuity and boundedness of $m$.}

Write $U=B\cap\{g\ne0\}$.
By \eqref{eq:m-formula}, $m\in C^1(U)$.
Moreover,
\[
    (\cos\theta,\sin\theta)
    =
    \frac{P^{-1}d}{|P^{-1}d|}
\]
is a $C^1$ map from $U$ into the unit circle.
It therefore admits a local $C^1$ angular
parametrisation at every point of $U$.
A global choice of $\theta$ is not required.

By \eqref{eq:gq-bounds} and \eqref{eq:identity},
\begin{equation}\label{eq:m-upper}
    m(x)|x-y|
    \le
    (|g|^2+|q|^2)^{1/2}
    \le\sqrt2|g(x)|.
\end{equation}
This proves continuity at the zeros of $g$
away from $y$, including boundary zeros.
Moreover,
\begin{equation}\label{eq:m-bounded}
    \sup_{B\setminus\{y\}}m
    \le
    \sqrt2\sup_{\overline B}
    \norm{\nabla^2v}_{\op}
    <\infty.
\end{equation}

\smallskip
\noindent
\emph{Step 2. A scalar subsolution inequality.}

Set $a=f'(v_1)$ and $b=f'(v_2)$.
The equation \eqref{eq:general} reads
\[
    av_{11}+bv_{22}=0.
\]
For each of the vector fields $X=g,Jq,d$, we have
\begin{equation}\label{eq:first-order}
    a\partial_1X_1+b\partial_2X_2=0,
    \qquad
    \partial_2X_1-\partial_1X_2=0.
\end{equation}
For $g$, these follow from the equation and
the equality of mixed derivatives; for $d$,
they follow directly from its definition.
For $Jq=(-q_2,q_1)$, we compute
\begin{align*}
    -a\partial_1q_2+b\partial_2q_1
    &=
    -\frac{ab}{\Lambda}v_{21}
    +\frac{ab}{\Lambda}v_{12}
    =0,\\
    -\partial_2q_2-\partial_1q_1
    &=
    -\frac{bv_{22}+av_{11}}{\Lambda}
    =0.
\end{align*}

Fix a point of $U$ and put $r=(a/b)^{1/2}$
at that point, holding $r$ constant during
the following differentiation.
Define
\[
    L=r\partial_1+\ii\partial_2,
    \qquad
    [X]=rX_1-\ii X_2.
\]
Then \eqref{eq:first-order} takes the
Cauchy--Riemann form
\begin{equation}\label{eq:CR}
    L[X]
    =
    r^2\partial_1X_1+\partial_2X_2
    +\ii r(\partial_2X_1-\partial_1X_2)
    =0
\end{equation}
at the chosen point, for $X=g,Jq,d$.

Applying $L$ to \eqref{eq:identity} and using
\eqref{eq:CR}, we obtain
\[
    [G_\vartheta]L\theta
    =
    [d]Lm
    =
    \frac{[G]}{m}Lm,
\]
where $G$ and $G_\vartheta$ are evaluated at
$(x,\theta(x))$.
Hence
\begin{equation}\label{eq:complex}
    mL\theta
    =
    \frac{[G]}{[G_\vartheta]}Lm.
\end{equation}
Since the point was arbitrary, this identity
holds throughout $U$, with no derivatives of $r$.

Writing
\[
    \frac{[G]}{[G_\vartheta]}=\mu+\ii\nu,
\]
the imaginary and real parts of \eqref{eq:complex}
give
\begin{align}
    m\partial_2\theta
    &=
    r\nu\partial_1m+\mu\partial_2m,
    \label{eq:imag}\\
    -m\partial_1\theta
    &=
    -\mu\partial_1m+\frac{\nu}{r}\partial_2m.
    \label{eq:real}
\end{align}
Multiplying \eqref{eq:imag} by $\partial_1m$
and \eqref{eq:real} by $\partial_2m$ and adding,
\begin{equation}\label{eq:positive}
    m(\partial_2\theta,-\partial_1\theta)
    \cdot\nabla m
    =
    \nu
    \left(
        r|\partial_1m|^2
        +\frac1r|\partial_2m|^2
    \right).
\end{equation}
By \eqref{eq:detP},
\[
    \det(G,G_\vartheta)
    =
    \det(g,Jq)
    =
    g\cdot q,
\]
and therefore
\[
    \nu
    =
    \frac{
        \operatorname{Im}
        ([G]\overline{[G_\vartheta]})
    }{|[G_\vartheta]|^2}
    =
    \frac{r\det(G,G_\vartheta)}
         {|[G_\vartheta]|^2}
    =
    \frac{r\,g\cdot q}{|[G_\vartheta]|^2}
    >0.
\]

To obtain the ellipticity bounds, observe that
\eqref{eq:gq-bounds} gives
\begin{align*}
    |[G]|^2+|[G_\vartheta]|^2
    &\le
    \max(r^2,1)(|G|^2+|G_\vartheta|^2)\\
    &=
    \max(r^2,1)(|g|^2+|q|^2)\\
    &\le
    2\max(r^2,1)|g|^2,
\end{align*}
whereas
\[
    |[G]|\,|[G_\vartheta]|
    \ge
    r\det(G,G_\vartheta)
    \ge
    r\delta|g|^2.
\]
Since $\sqrt\delta\le r\le\delta^{-1/2}$,
we have
\begin{equation}\label{eq:coeff}
\begin{split}
    \nu
    &\ge
    \frac{r\delta}{2\max(r^2,1)}
    \ge\frac{\delta^{3/2}}2,\\
    |\mu+\ii\nu|
    &\le
    \frac{|[G]|^2}{r\,g\cdot q}
    \le2\delta^{-3/2}.
\end{split}
\end{equation}

Define
\[
    j
    =
    m(\partial_2\theta,-\partial_1\theta)
    =
    -mJ\nabla\theta.
\]
This vector field is well defined on $U$,
since any two local choices of $\theta$ differ
locally by an integer multiple of $2\pi$.
By \eqref{eq:imag}, \eqref{eq:real},
\eqref{eq:positive} and \eqref{eq:coeff},
\begin{equation}\label{eq:ellipticity}
    j\cdot\nabla m
    \ge c_\delta|\nabla m|^2,
    \qquad
    |j|\le C_\delta|\nabla m|,
\end{equation}
where $c_\delta,C_\delta>0$ depend only on $\delta$.
Finally, since
$\diver(\partial_2\theta,-\partial_1\theta)=0$
in distributions,
\begin{equation}\label{eq:subsolution}
    \diver j
    =
    \nabla m\cdot
    (\partial_2\theta,-\partial_1\theta)
    =
    \frac1m j\cdot\nabla m
    \ge0
    \qquad\text{in }\mathcal D'(U).
\end{equation}

\smallskip
\noindent
\emph{Step 3. Caccioppoli inequality and removal
of the puncture.}

Let $k>\sup_{\partial B}m$ and put $T=(m-k)_+$.
By continuity, $T$ vanishes near $\partial B$
and locally near every zero of $g$ different from $y$.
For any nonnegative Lipschitz cutoff $\eta$ vanishing
near $y$, the function $\eta^2T$ has compact support
in $U$ and belongs to $W^{1,2}_0(U)$.
Testing \eqref{eq:subsolution} with $\eta^2T$ gives
\[
    0\ge
    \int_U j\cdot\nabla(\eta^2T)\dd x
    =
    \int_U\eta^2j\cdot\nabla T\dd x
    +2\int_U\eta Tj\cdot\nabla\eta\dd x.
\]
Using
$\nabla T=\mathbf1_{\{m>k\}}\nabla m$
and \eqref{eq:ellipticity}, we obtain
\begin{align*}
    c_\delta\int_U\eta^2|\nabla T|^2\dd x
    &\le
    2C_\delta
    \int_U\eta T|\nabla T||\nabla\eta|\dd x\\
    &\le
    \frac{c_\delta}{2}
    \int_U\eta^2|\nabla T|^2\dd x
    +
    \frac{2C_\delta^2}{c_\delta}
    \int_U T^2|\nabla\eta|^2\dd x.
\end{align*}
Absorbing the first term yields
\begin{equation}\label{eq:caccioppoli}
    \int_U\eta^2|\nabla T|^2\dd x
    \le
    C'_\delta\int_U T^2|\nabla\eta|^2\dd x,
    \qquad
    C'_\delta=\frac{4C_\delta^2}{c_\delta^2}.
\end{equation}

To remove the puncture at $y$, we use the fact
that a point has zero $2$-capacity in the plane.
For $0<\rho<s$ and $t=|x-y|$, define
\[
    \eta_\rho(x)=
    \begin{cases}
        0,&0\le t\le\rho^2/s,\\[2pt]
        \displaystyle
        \frac{\log(st/\rho^2)}{\log(s/\rho)},
        &\rho^2/s<t<\rho,\\[6pt]
        1,&t\ge\rho.
    \end{cases}
\]
Then $\eta_\rho$ vanishes near $y$ and converges
pointwise to one on $B\setminus\{y\}$.
Moreover,
\[
    \int_B|\nabla\eta_\rho|^2\dd x
    =
    \frac{2\pi}{\log^2(s/\rho)}
    \int_{\rho^2/s}^{\rho}\frac{\dd t}{t}
    =
    \frac{2\pi}{\log(s/\rho)}
    \longrightarrow0
    \qquad(\rho\downarrow0).
\]
See also \cite[Remark 2.1]{Mooney}.

By \eqref{eq:caccioppoli} and \eqref{eq:m-bounded},
\[
    \int_U\eta_\rho^2|\nabla T|^2\dd x
    \le
    \frac{
        2\pi C'_\delta
        \norm{T}_{L^\infty(U)}^2
    }{\log(s/\rho)}
    \longrightarrow0.
\]
Here $v$ and $\delta$ are fixed.
Fatou's lemma gives
\[
    \int_U|\nabla T|^2\dd x=0.
\]
Extending $T$ by zero at the zeros of $g$ away
from $y$, we have
$T\in W^{1,\infty}_{\loc}(B\setminus\{y\})$
and $\nabla T=0$ almost everywhere there.
Since $B\setminus\{y\}$ is connected and
$T=0$ near $\partial B$, it follows that
$T=0$ throughout $B\setminus\{y\}$.

Letting $k\downarrow\sup_{\partial B}m$ yields
\[
    \sup_{B\setminus\{y\}}m
    \le
    \sup_{\partial B}m
    \le
    \frac{\sqrt2}{s}\osc_B\nabla v,
\]
where the last inequality follows from
\eqref{eq:m-upper} on $\partial B$.
\end{proof}

\section{Consequences of the maximum principle}

We retain the hypotheses and notation of Section 3.
We write
\[
    f(\nabla v)=(f(v_1),f(v_2))
\]
and denote by $e_1,e_2$ the coordinate unit vectors.

\begin{proposition}\label{prop:increment}
For every $x\in B$,
\begin{equation}\label{eq:general-increment}
\begin{split}
    &\bigl(f(\nabla v(x))-f(\nabla v(y))\bigr)
    \cdot
    \bigl(\nabla v(x)-\nabla v(y)\bigr)\\
    &\qquad\le
    \frac{2\Lambda}{s}\osc_B\nabla v\,
    |\nabla v(x)-\nabla v(y)|\,|x-y|.
\end{split}
\end{equation}
\end{proposition}

\begin{proof}
The assertion is immediate if $g=0$.
Otherwise, by \eqref{eq:identity},
\[
    md=Pe,
    \qquad e=(\cos\theta,\sin\theta),
    \qquad |e|=1.
\]
The singular values $\sigma_1\ge\sigma_2>0$
of $P$ satisfy
\[
    \sigma_1\sigma_2=\det P=g\cdot q,
    \qquad
    \sigma_1=\norm{P}_{\op}.
\]
By \eqref{eq:gq-bounds},
\[
    \norm{P}_{\op}
    \le
    (|g|^2+|q|^2)^{1/2}
    \le\sqrt2|g|.
\]
Consequently,
\[
    m|x-y|
    =
    |Pe|
    \ge
    \sigma_2
    =
    \frac{g\cdot q}{\norm{P}_{\op}}
    \ge
    \frac{g\cdot q}{\sqrt2|g|}.
\]
Combining this with \eqref{eq:max} gives
\[
    g\cdot q
    \le
    \frac2s\osc_B\nabla v\,|g|\,|x-y|.
\]
Substitution of \eqref{eq:gq} yields
\eqref{eq:general-increment}.
\end{proof}

\begin{proposition}\label{prop:axial}
For each $i=1,2$ and $0<|h|<s$,
\begin{equation}\label{eq:axial}
    |f(v_i(y+he_i))-f(v_i(y))|
    \le
    \frac{\sqrt2\Lambda}{s}
    \osc_B\nabla v\,|h|.
\end{equation}
In particular,
\begin{equation}\label{eq:flux-general}
    \max_{i=1,2}
    \norm{\partial_i f(v_i)}_{L^\infty(B_{s/2}(y))}
    \le
    \frac{2\sqrt2\Lambda}{s}\osc_B\nabla v.
\end{equation}
\end{proposition}

\begin{proof}
It suffices to consider $i=1$.
Let $x=y+he_1$ and suppose $g(x)\ne0$.
Then $d=(0,h)$ and \eqref{eq:identity} gives
\[
    g_1\cos\theta-q_2\sin\theta=0,
    \qquad
    g_2\cos\theta+q_1\sin\theta=mh.
\]
By \eqref{eq:gq-bounds}, the vector $(q_2,g_1)$
is nonzero.
The first identity implies that
$(\cos\theta,\sin\theta)$ is parallel to $(q_2,g_1)$.
Substituting into the second gives
\[
    |h|m
    =
    \frac{g\cdot q}{(g_1^2+q_2^2)^{1/2}}.
\]
By \eqref{eq:gq-bounds},
\begin{align*}
    q_1^2(g_1^2+q_2^2)
    &=
    (g_1q_1)^2+q_1^2q_2^2\\
    &\le
    (g_1q_1)^2+(g_1q_1)(g_2q_2)\\
    &\le
    (g\cdot q)^2.
\end{align*}
Thus $|q_1|\le |h|m$ and, by \eqref{eq:max},
\[
    |f(v_1(y+he_1))-f(v_1(y))|
    =
    \Lambda|q_1|
    \le
    \Lambda|h|m
    \le
    \frac{\sqrt2\Lambda}{s}\osc_B\nabla v\,|h|.
\]
If $g=0$, the increment vanishes.
Interchanging the coordinates proves
\eqref{eq:axial} for $i=2$.

Dividing \eqref{eq:axial} by $|h|$
and letting $h\to0$ gives
\[
    |\partial_i f(v_i)(y)|
    \le
    \frac{\sqrt2\Lambda}{s}\osc_B\nabla v.
\]
For any $z\in B_{s/2}(y)$, apply this estimate
on $B_{s/2}(z)\Subset B$.
The corresponding normalising constant and
oscillation are bounded above by $\Lambda$
and $\osc_B\nabla v$, respectively.
Hence
\[
    |\partial_i f(v_i)(z)|
    \le
    \frac{2\sqrt2\Lambda}{s}\osc_B\nabla v,
\]
which proves \eqref{eq:flux-general}.
\end{proof}

\begin{remark}
The estimates of Propositions~\ref{prop:increment}
and \ref{prop:axial} depend on $f$ only through
the upper bound $\Lambda$ for $f'$.
\end{remark}

\section{Proof of the main results}

\subsection{Uniform estimates for the regularised solutions}

Throughout this and the following subsection, we assume $p>2$.
Let $u_\varepsilon$ be the minimiser constructed
in Section 2. For a disk $B_R\Subset D$, set
\[
    M_\varepsilon
    =
    \norm{\nabla u_\varepsilon}_{L^\infty(B_R)},
    \qquad
    \Lambda_\varepsilon
    =
    M_\varepsilon^{p-2}+\varepsilon,
    \qquad
    \alpha=\frac1{p-1}.
\]

\begin{lemma}\label{lem:uniform}
There exists $C_p>0$ such that
\begin{equation}\label{eq:reg-holder}
    [\nabla u_\varepsilon]_{C^{0,\alpha}(B_{R/2})}
    \le
    C_pR^{-\alpha}
    (M_\varepsilon^{p-1}
        +\varepsilon M_\varepsilon)^\alpha
\end{equation}
and
\begin{equation}\label{eq:reg-flux}
    \max_{i=1,2}
    \norm{
        \partial_i f_\varepsilon(u_{\varepsilon,i})
    }_{L^\infty(B_{R/2})}
    \le
    4\sqrt2R^{-1}
    (M_\varepsilon^{p-1}
        +\varepsilon M_\varepsilon).
\end{equation}
\end{lemma}

\begin{proof}
Fix $y\in B_{R/2}$ and put $s=R/4$.
On $B=B_s(y)\Subset B_R$, apply
Proposition~\ref{prop:increment} with
$v=u_\varepsilon$ and $f=f_\varepsilon$.
By \eqref{eq:f-eps},
\[
    \Lambda\le\Lambda_\varepsilon,
    \qquad
    \osc_B\nabla u_\varepsilon\le2M_\varepsilon.
\]
For $x\in B\setminus\{y\}$, write
\[
    g=\nabla u_\varepsilon(x)
      -\nabla u_\varepsilon(y).
\]
By \eqref{eq:f-eps} and \eqref{eq:mono},
\begin{align*}
    &\bigl(
        f_\varepsilon(\nabla u_\varepsilon(x))
        -f_\varepsilon(\nabla u_\varepsilon(y))
    \bigr)\cdot g\\
    &\qquad=
    \sum_{i=1}^2
    \bigl(
        f_\varepsilon(u_{\varepsilon,i}(x))
        -f_\varepsilon(u_{\varepsilon,i}(y))
    \bigr)g_i\\
    &\qquad\ge
    \frac{2^{2-p}}{p-1}
    \sum_{i=1}^2|g_i|^p\\
    &\qquad\ge c_p|g|^p.
\end{align*}
On the other hand, \eqref{eq:general-increment} gives
\begin{align*}
    &\bigl(
        f_\varepsilon(\nabla u_\varepsilon(x))
        -f_\varepsilon(\nabla u_\varepsilon(y))
    \bigr)\cdot g\\
    &\qquad\le
    \frac{2\Lambda}{s}
    \osc_B\nabla u_\varepsilon\,|g|\,|x-y|\\
    &\qquad\le
    16R^{-1}\Lambda_\varepsilon
    M_\varepsilon|g|\,|x-y|.
\end{align*}
Combining the two inequalities and dividing
by $|g|$ when $g\ne0$, we obtain
\[
    |g|^{p-1}
    \le
    C_pR^{-1}
    \Lambda_\varepsilon M_\varepsilon|x-y|.
\]
Consequently,
\[
    |\nabla u_\varepsilon(x)
      -\nabla u_\varepsilon(y)|
    \le
    C_p(\Lambda_\varepsilon M_\varepsilon)^\alpha
    \left(\frac{|x-y|}{R}\right)^\alpha
\]
whenever $0<|x-y|<R/4$.

For $x,y\in B_{R/2}$ with $|x-y|\ge R/4$,
\[
    |\nabla u_\varepsilon(x)
      -\nabla u_\varepsilon(y)|
    \le
    2M_\varepsilon
    \le
    2\cdot4^\alpha M_\varepsilon
    \left(\frac{|x-y|}{R}\right)^\alpha.
\]
Since
$(\Lambda_\varepsilon M_\varepsilon)^\alpha
\ge M_\varepsilon$,
the two estimates give \eqref{eq:reg-holder}.

For the flux estimate, apply
Proposition~\ref{prop:axial} on $B_R$.
By \eqref{eq:flux-general},
\begin{align*}
    \max_{i=1,2}
    \norm{
        \partial_i f_\varepsilon(u_{\varepsilon,i})
    }_{L^\infty(B_{R/2})}
    &\le
    \frac{2\sqrt2\Lambda_\varepsilon}{R}
    \osc_{B_R}\nabla u_\varepsilon\\
    &\le
    \frac{4\sqrt2}{R}
    \Lambda_\varepsilon M_\varepsilon.
\end{align*}
Substituting the definition of $\Lambda_\varepsilon$
gives \eqref{eq:reg-flux}.
\end{proof}

\subsection{Passage to the weak solution}

\begin{proof}[Proof of the Main Theorem and Theorem~\ref{thm:quantitative} for $p>2$]
By Lemmas~\ref{lem:reg} and \ref{lem:uniform},
the gradients $\nabla u_\varepsilon$ are locally
uniformly bounded and equicontinuous on $D$.
The Arzel\`a--Ascoli theorem and the strong
$W^{1,p}(D)$ convergence therefore give
\[
    \nabla u_\varepsilon\longrightarrow\nabla u
    \qquad\text{locally uniformly in }D,
\]
where the limit is a continuous representative
of the weak gradient.
Uniqueness of this limit gives convergence of
the whole family.

Since $p>2$, Sobolev embedding also gives local
uniform convergence of $u_\varepsilon$ to $u$.
For any segment $[x,x+h]\subset D$, passing to the
limit in
\[
    u_\varepsilon(x+h)-u_\varepsilon(x)
    =
    \int_0^1
    \nabla u_\varepsilon(x+th)\cdot h\dd t
\]
yields
\[
    u(x+h)-u(x)
    =
    \int_0^1\nabla u(x+th)\cdot h\dd t.
\]
Thus $u\in C^1(D)$ and its classical gradient
agrees with the weak gradient.

For every $B_R\Subset D$, uniform convergence
on $\overline{B_R}$ gives
\[
    M_\varepsilon
    \longrightarrow
    M:=\norm{\nabla u}_{L^\infty(B_R)}.
\]
Passing to the limit in \eqref{eq:reg-holder}
at each pair of distinct points of $B_{R/2}$
and taking the supremum gives
\[
    [\nabla u]_{C^{0,\alpha}(B_{R/2})}
    \le C_pR^{-\alpha}M,
\]
proving \eqref{eq:holder}.

By \eqref{eq:f-eps} and the local uniform
convergence of the gradients,
\[
    f_\varepsilon(u_{\varepsilon,i})
    \longrightarrow
    \frac{a_p(u_i)}{p-1}
    \qquad
    \text{uniformly on }\overline{B_R}.
\]
For $\varphi\in C_c^\infty(B_{R/2})$,
integration by parts gives
\begin{align*}
    \langle\partial_i a_p(u_i),\varphi\rangle
    &=
    -\int_{B_{R/2}}
    a_p(u_i)\partial_i\varphi\dd x\\
    &=
    -(p-1)\lim_{\varepsilon\downarrow0}
    \int_{B_{R/2}}
    f_\varepsilon(u_{\varepsilon,i})
    \partial_i\varphi\dd x\\
    &=
    (p-1)\lim_{\varepsilon\downarrow0}
    \int_{B_{R/2}}
    \partial_i f_\varepsilon(u_{\varepsilon,i})
    \varphi\dd x.
\end{align*}
By \eqref{eq:reg-flux},
\[
    |\langle\partial_i a_p(u_i),\varphi\rangle|
    \le
    C_pR^{-1}M^{p-1}
    \norm{\varphi}_{L^1(B_{R/2})}.
\]
By density and $L^1$ duality,
$\partial_i a_p(u_i)\in L^\infty(B_{R/2})$, with
\[
    \max_{i=1,2}
    \norm{\partial_i a_p(u_i)}_{L^\infty(B_{R/2})}
    \le
    C_pR^{-1}M^{p-1},
\]
proving \eqref{eq:flux}.

Every disk $B_R\Subset\Omega$ is compactly
contained in a slightly larger concentric disk
$D\Subset\Omega$. This proves Theorem~\ref{thm:quantitative}
for $p>2$ and, in particular, establishes that
$u\in C^{1,1/(p-1)}_{\loc}(\Omega)$.

It remains to verify sharpness.
Following \cite[Remark 1.1]{BB}, let
$p'=p/(p-1)$ and consider the normalised
version of the example from the introduction,
\[
    u_*(x_1,x_2)
    =
    \frac{|x_1|^{p'}-|x_2|^{p'}}{p'},
    \qquad (x_1,x_2)\in\R^2.
\]
Its gradient is
\[
    \nabla u_*
    =
    (|x_1|^{p'-2}x_1,-|x_2|^{p'-2}x_2),
\]
with the components interpreted by continuity
at zero.
Since $(p'-1)(p-1)=1$,
\[
    \bigl(
        a_p((u_*)_1),
        a_p((u_*)_2)
    \bigr)
    =
    (x_1,-x_2).
\]
This vector field has zero divergence, so $u_*$
is a local weak solution of \eqref{eq:main}.
For any $\beta>p'-1$, however,
\[
    \frac{|(u_*)_1(t,0)-(u_*)_1(0,0)|}{t^\beta}
    =
    t^{p'-1-\beta}
    \longrightarrow\infty
    \qquad(t\downarrow0).
\]
Thus the exponent $p'-1=1/(p-1)$ is sharp.
\end{proof}

\subsection{The singular regime}

Let $1<p<2$ and set $q=p/(p-1)>2$.
We recall the planar duality observation of
\cite[Remark 1.2]{BB}.
On any disk $D\Subset\Omega$, there exists
a stream function $v\in W^{1,q}(D)$ such that
\[
    v_1=a_p(u_2),
    \qquad
    v_2=-a_p(u_1).
\]
Indeed, the existence of $v$ follows from
\eqref{eq:main} and the Poincar\'e lemma.
Since $a_q=a_p^{-1}$, we have
\[
    a_q(v_1)=u_2,
    \qquad
    a_q(v_2)=-u_1.
\]
Consequently,
\[
    \partial_1 a_q(v_1)+\partial_2 a_q(v_2)
    =
    \partial_1 u_2-\partial_2 u_1
    =
    0
\]
in the distributional sense.
Thus $v$ is a local weak solution of the
orthotropic $q$-Laplace equation.

By the result already established for $q>2$,
we have
\[
    v\in C^{1,1/(q-1)}_{\loc}(D).
\]
Since $a_q$ is locally Lipschitz and
\[
    \nabla u=(-a_q(v_2),a_q(v_1)),
\]
this immediately gives
\[
    u\in C^{1,p-1}_{\loc}(D).
\]
We now show that the two-point estimate of
Proposition~\ref{prop:increment} yields
the stronger exponent $p/2$.

Fix a disk $B_R\Subset D$ and set
\[
    M=\norm{\nabla u}_{L^\infty(B_R)},
    \qquad
    N=\norm{\nabla v}_{L^\infty(B_R)}.
\]
We may assume $M>0$, since otherwise the estimate
is immediate.
By the definition of $v$,
\[
    N\le C_p M^{p-1}.
\]
Moreover, \eqref{eq:holder} applied to $v$
with exponent $q$ gives
\begin{equation}\label{eq:dual-holder}
    |\nabla v(x)-\nabla v(y)|
    \le
    C_p M^{p-1}
    \left(\frac{|x-y|}{R}\right)^{p-1}
\end{equation}
for every $x,y\in B_{R/2}$.

Fix $y\in B_{R/2}$ and put $s=R/4$.
Applying Proposition~\ref{prop:increment}
to the regularised solutions associated with $v$
on $B_s(y)$ and passing to the limit as in the
preceding subsection, we obtain
\begin{align*}
    &\bigl(a_q(\nabla v(x))
          -a_q(\nabla v(y))\bigr)
    \cdot
    \bigl(\nabla v(x)-\nabla v(y)\bigr)\\
    &\qquad\le
    C_p R^{-1}N^{q-1}
    |\nabla v(x)-\nabla v(y)|\,|x-y|\\
    &\qquad\le
    C_p R^{-1}M
    |\nabla v(x)-\nabla v(y)|\,|x-y|
\end{align*}
whenever $|x-y|<R/4$.
Here we have used $(p-1)(q-1)=1$.

By the definition of the stream function,
the left-hand side equals
\[
    \sum_{i=1}^2
    \bigl(a_p(u_i(x))-a_p(u_i(y))\bigr)
    \bigl(u_i(x)-u_i(y)\bigr).
\]
Since $1<p<2$, for $s,t\in[-M,M]$ we have
\[
    (a_p(t)-a_p(s))(t-s)
    \ge
    (p-1)M^{p-2}|t-s|^2.
\]
Consequently,
\begin{align*}
    M^{p-2}|\nabla u(x)-\nabla u(y)|^2
    &\le
    C_p R^{-1}M
    |\nabla v(x)-\nabla v(y)|\,|x-y|\\
    &\le
    C_p M^p
    \left(\frac{|x-y|}{R}\right)^p,
\end{align*}
where the last inequality follows from
\eqref{eq:dual-holder}.
It follows that
\[
    |\nabla u(x)-\nabla u(y)|
    \le
    C_p M
    \left(\frac{|x-y|}{R}\right)^{p/2}.
\]
For $x,y\in B_{R/2}$ with $|x-y|\ge R/4$,
the same estimate follows from the trivial bound
$|\nabla u(x)-\nabla u(y)|\le2M$.
Thus
\[
    [\nabla u]_{C^{0,p/2}(B_{R/2})}
    \le
    C_p R^{-p/2}
    \norm{\nabla u}_{L^\infty(B_R)}.
\]
This proves \eqref{eq:holder} in the singular regime.

The case $p=2$ is, of course, classical
by Weyl's lemma and standard harmonic estimates.

\subsection{Sharpness in the singular regime}

Unlike in the degenerate regime, the example
of Bousquet and Brasco does not yield the
sharp gradient H\"older exponent for $1<p<2$.
We establish sharpness by the following
construction.

\begin{proposition}
Let $1<p<2$. There exists a local weak solution
of \eqref{eq:main} whose gradient fails to be
locally $\beta$-H\"older continuous for every
$\beta>p/2$.
\end{proposition}

\begin{proof}
Set $q=p/(p-1)$ and write
\[
    a(s)=a_p(1+s),
    \qquad
    b(t)=a_q(t-1).
\]
We seek a solution parametrised by
\[
    \nabla u=(1+s,b(t)),
    \qquad
    a_p(\nabla u)=(a(s),t-1).
\]
Writing $x_1=X(s,t)$ and $x_2=Y(s,t)$,
the equality of mixed derivatives and
\eqref{eq:main} become, by the inverse
matrix formula,
\[
    X_t=b'(t)Y_s,
    \qquad
    X_s=-a'(s)Y_t.
\]
The compatibility condition for this system is
\[
    b'(t)Y_{ss}+a'(s)Y_{tt}=0.
\]
We therefore take the simplest non-affine
solution $Y(s,t)=st$.
Integrating the preceding identities gives
\begin{equation}\label{eq:sharp-singular-map}
    \begin{aligned}
        x_1
        &=
        \int_1^t \tau b'(\tau)\dd\tau
        -
        \int_0^s \sigma a'(\sigma)\dd\sigma,\\
        x_2&=st.
    \end{aligned}
\end{equation}

This parametrisation is invertible near
$(s,t)=(0,1)$.
Indeed, keeping $x_2$ fixed and substituting
$s=x_2/t$, we obtain
\[
    \frac{\dd x_1}{\dd t}
    =
    t b'(t)+\frac{s^2}{t}a'(s)>0
\]
except at $(0,1)$.
Strict monotonicity and continuity give
a continuous local inverse.
More precisely, one may fix a small interval
about $t=1$ and then restrict $|x_2|$ so that
the values of $x_1$ at the endpoints of
this interval lie on opposite sides of zero.
The image therefore contains a neighbourhood
of the origin.

Moreover,
\[
    \det
    \begin{pmatrix}
        X_s&X_t\\
        Y_s&Y_t
    \end{pmatrix}
    =
    -s^2a'(s)-t^2b'(t),
\]
which vanishes only at $(0,1)$ in a
sufficiently small neighbourhood.
The inverse is therefore $C^1$ away from
the origin in physical coordinates.

Consequently, the prescribed gradient is curl-free and its flux
is divergence-free away from the origin. Both fields are
continuous, so these identities extend distributionally across
the origin by integration by parts outside $B_\varepsilon$,
since the corresponding boundary terms satisfy
\[
    \left|\int_{\partial B_\varepsilon}
    \phi F\cdot\nu\,dS\right|
    \leq 2\pi\varepsilon
    \|\phi\|_{L^\infty(B)}
    \|F\|_{L^\infty(B)}
    \longrightarrow 0,
\]
where $B$ is a sufficiently small disk about the origin,
$\phi\in C_c^\infty(B)$, and $F$ denotes either the rotated
prescribed gradient or its nonlinear flux. By the Poincaré
lemma, the prescribed gradient defines a $C^1$ function $u$
on $B$, which is a local weak solution of~(1).

For $h,r>0$ small, consider the parameter
pairs
\[
    (r,1+h^{p-1}),
    \qquad
    (r(1+h^{p-1}),1).
\]
The corresponding physical points $x,y$
have the same second coordinate.
Hence
\[
    |u_1(x)-u_1(y)|=rh^{p-1},
\]
whereas
\begin{align*}
    |x-y|
    &=
    \int_1^{1+h^{p-1}}
        \tau b'(\tau)\dd\tau
    +
    \int_r^{r(1+h^{p-1})}
        \sigma a'(\sigma)\dd\sigma\\
    &\le
    C_p\bigl(h+r^2h^{p-1}\bigr).
\end{align*}
Here the first integral is bounded by
$C_ph$, since
\[
    b(1+h^{p-1})-b(1)=h,
\]
while the second estimate follows from
the local boundedness of $a'$.

Balancing the two terms in the preceding
estimate by choosing
\[
    r=h^{1-p/2},
\]
we obtain
\[
    |\nabla u(x)-\nabla u(y)|\ge h^{p/2},
    \qquad
    |x-y|\le C_ph.
\]
Since $x,y\to0$ as $h\downarrow0$, for every
$\beta>p/2$ we have
\[
    \frac{|\nabla u(x)-\nabla u(y)|}
         {|x-y|^\beta}
    \ge
    c_{p,\beta}h^{p/2-\beta}
    \longrightarrow\infty.
\]
Thus the exponent $p/2$ is sharp.
\end{proof}

This completes the proof of the Main Theorem.

\subsection*{AI disclosure}

During the development of this work, the author
used large language models from OpenAI (ChatGPT)
to assist in literature search, exploration of mathematical ideas, refinement of proofs, and the preparation of the manuscript. The author takes full
responsibility for the mathematical content of
this article.

\end{document}